%% file: main.tex
\renewcommand{\encodingdefault}{T1}
\documentclass[journal]{IEEEtran}
\usepackage[T1]{fontenc}
\usepackage{iftex}
\ifXeTeX
  \usepackage[no-math]{fontspec}
  \IfFontExistsTF{Times New Roman}{%
    \newfontfamily\appendixfont{Times New Roman}%
  }{\newcommand{\appendixfont}{\normalfont}}
  \renewcommand{\encodingdefault}{T1}
  \renewcommand{\rmdefault}{ptm}
\else
  \newcommand{\appendixfont}{\normalfont}
\fi

\usepackage{amsmath,amssymb,booktabs,graphicx,xcolor}
\definecolor{citeblue}{HTML}{0000FF}
\usepackage[unicode,colorlinks=true,linkcolor=black,citecolor=citeblue,
  urlcolor=citeblue,bookmarksnumbered=true]{hyperref}
\hypersetup{
  pdftitle={Dual Extreme Point Method for Accelerating Max-Min Problems in Two-Stage Robust SCUC},
  pdfauthor={Yan Meng, Lei Yan, Jiayu Han, Hongxing Ye, Zuyi Li}}
\newcommand{\paperref}[1]{%
  \hyperlink{cite.#1}{\textcolor{citeblue}{\begin{NoHyper}\cite{#1}\end{NoHyper}}}}
\DeclareMathSymbol{\itGamma}{\mathalpha}{letters}{"00}
\newcommand{\bmi}[1]{\boldsymbol{#1}}
\newfont{\abstractsymbolfont}{cmsy10 at9pt}
\newcommand{\speeduptimes}{{\abstractsymbolfont\char2}}
\newtheorem{theorem}{Theorem}
\newcounter{algorithm}
\newcommand{\methodheadingpunct}{:}
\title{Dual Extreme Point Method for Accelerating\\Max-Min Problems in Two-Stage Robust SCUC}
\author{\parbox[t]{\textwidth}{\centering
Yan Meng, Lei Yan,~\IEEEmembership{Member,~IEEE,}
Jiayu Han,
Hongxing~Ye,~\IEEEmembership{Senior Member,~IEEE,}
Zuyi~Li,~\IEEEmembership{Fellow,~IEEE}\par}}

\makeatletter
\def\section{\@startsection{section}{1}{\z@}{5pt plus 1pt minus 1pt}%
  {3pt plus 1pt minus 1pt}{\normalfont\normalsize\centering\scshape}}
\def\subsection{\@startsection{subsection}{2}{\z@}{3.5pt plus 1pt minus 1pt}%
  {2pt plus .5pt minus .5pt}{\normalfont\normalsize\itshape}}
\g@addto@macro\normalsize{%
  \fontsize{10pt}{10.83pt}\selectfont%
  \setlength{\abovedisplayskip}{2.2pt plus .5pt minus .5pt}%
  \setlength{\belowdisplayskip}{2.2pt plus .5pt minus .5pt}%
  \setlength{\abovedisplayshortskip}{1.5pt plus .5pt minus .5pt}%
  \setlength{\belowdisplayshortskip}{1.5pt plus .5pt minus .5pt}}
\def\@begintheorem#1#2{\@IEEEtmpitemindent\itemindent\relax\topsep 0pt\rmfamily\trivlist%
    \item[]\textbf{\textit{#1\ #2\methodheadingpunct}} \itemindent\@IEEEtmpitemindent\relax}
\def\@opargbegintheorem#1#2#3{\@IEEEtmpitemindent\itemindent\relax\topsep 0pt\rmfamily\trivlist%
    \item[]\textbf{\textit{#1\ #2\ (#3):}} \itemindent\@IEEEtmpitemindent\relax}
\def\@IEEEproof[#1]{\@IEEEQEDshowtrue\par\noindent{\normalfont\bfseries\itshape #1\methodheadingpunct{} }}

\makeatother
\newenvironment{casefigure}[1]{%
  \par\addvspace{2.5pt}\noindent\begin{minipage}{\columnwidth}%
  \refstepcounter{figure}\label{#1}\centering}{%
  \end{minipage}\par\addvspace{2.5pt}}
\newcommand{\casecaption}[1]{\par\vspace{1.1pt}%
  {\normalfont\footnotesize\raggedright Fig.~\thefigure.\enspace #1\par}}
\newenvironment{casetable}[2]{%
  \par\addvspace{4.5pt}\noindent\begin{minipage}{\columnwidth}%
  \refstepcounter{table}\label{#1}\centering\footnotesize
  \mbox{TABLE~\thetable\quad #2}\par\vspace{3pt}%
  \setlength{\tabcolsep}{0pt}\setlength{\aboverulesep}{1pt}%
  \setlength{\belowrulesep}{1pt}\renewcommand{\arraystretch}{1.05}}{%
  \end{minipage}\par\addvspace{7.5pt}}
\IEEEaftertitletext{\vspace{-31pt}}
\begin{document}
\maketitle
\raggedbottom
\setlength{\parindent}{9pt}
\thinmuskip=2.5mu
\medmuskip=3.3mu plus 1.6mu minus 2.5mu
\thickmuskip=4mu plus 3mu
\frenchspacing
\tolerance=1750
\pretolerance=200
\emergencystretch=4pt
\spaceskip=2.1pt plus 1.6pt minus .8pt\relax
\begin{abstract}
In two-stage robust security-constrained unit commitment, the max-min subproblem (SP) identifies a worst-case scenario and determines whether redispatch can accommodate it. Unlike conventional duality-based SP reformulations which yield time-consuming mixed-integer programs, we propose a fast method for scanning the extreme points of the dual of the SP's inner problem, denoted as DEPs, by exploiting their structure shaped by the physical constraints of redispatch. Lagrange multipliers of flow limits are proved for the first time to be binary at every DEP of each SP considering flow limits of a single line, and an explicit finite set of candidate DEPs is further derived. Scanning these candidates solves each single-line SP exactly, and the largest-violation scenario across all lines enables a master problem update without solving the full SP. Extensive tests confirm speedups of \mbox{1.47-3.73\speeduptimes{}} in total solution time and \mbox{7.49-24.48\speeduptimes{}} in~infeasibility~detection.
\end{abstract}
\vspace{-2pt}
\vspace{-1pt}

\section{Introduction}
Uncertainties in renewable generation and demand pose challenges for day-ahead power system scheduling. Two-stage robust security-constrained unit commitment (RSCUC) determines a base-case schedule that admits feasible redispatch for every realization in a prescribed uncertainty set~\paperref{wei}. For a given schedule, a max-min subproblem (SP) identifies a worst-case realization by maximizing the total constraint violation that remains after optimal redispatch.

Decomposition algorithms such as column-and-constraint generation (CCG)~\paperref{zeng} and Benders decomposition (BD)~\paperref{rahmaniani} are widely used to solve two-stage RSCUC by alternating between a master problem and the SP. Despite differences in the information returned to the master, both frameworks share the computational bottleneck of repeatedly solving the time-consuming SP, which is NP-hard in general~\paperref{congestion}. In challenging cases, even one hour may not suffice to solve a single max-min SP to the prescribed optimality tolerance~\paperref{congestion}.

A common approach to solving the max-min SP dualizes the inner linear program and yields a nonconvex maximization problem with bilinear uncertainty-multiplier products. Extreme-point (EP) methods exploit the existence of a worst-case scenario at a vertex of the uncertainty set and encode its vertices using binary variables to linearize these products~\paperref{zhang}. Their applicability and model size depend on the availability and complexity of an explicit vertex representation. Binary expansion (BE) approximates bounded dual multipliers using weighted binary digits~\paperref{ye}. Additional digits tighten the truncation error bound at the cost of more binary variables and linearization constraints, with a single 24-h~SP on the IEEE 118-bus system retaining over 160,000 binary variables. Both approaches can yield mixed-integer programs (MIPs) that are costly to solve. Since any violating scenario \mbox{suffices} for a master update,~\paperref{simchilevi} terminates the recast MIPs at a relatively loose, prespecified optimality gap to accelerate its solution. These~techniques are developed for solving the general-purpose max-min SP, leaving the inherent physical structure of Two-Stage RSCUC largely unexploited.

{\spaceskip=2.96pt plus 1.8pt minus .8pt\relax This letter, for the first time, reveals and exploits the dual extreme-point (DEP) structure of the inner redispatch problem to accelerate max-min SPs in two-stage RSCUC.\linebreak A DEP is a vertex of the dual feasible region of the redispatch problem. We establish a necessary and sufficient rank criterion for DEPs shaped by system-level and unit-wise constraints. We further prove that the Lagrange multipliers of flow limits are binary at every DEP for an SP retaining flow limits of a single line, and derive an explicit finite set of candidate DEPs. With this property, a fast DEP scanning method is proposed to solve each \mbox{single-line SP} exactly and enable master updates without solving time-consuming MIP reformulations of the full SP. The DEP method achieves substantial speedups \mbox{under both} CCG and BD frameworks across diverse two-stage \mbox{RSCUC test cases.}\par}

\section{Fast Dual Extreme Point Scanning Method}
\subsection{Two-Stage Robust SCUC Model}

A day-ahead schedule \(\bmi{x}=(\bmi{u},\bmi{p})\) comprises binary commitment decisions \(\bmi{u}\) and base dispatch \(\bmi{p}\). The two-stage RSCUC minimizes operating cost \(C(\bmi{x})\) while requiring a feasible dispatch \(\bmi{y}\) for every net-load error scenario \(\bmi{\epsilon}\in\mathcal U\)~\paperref{ye}.
\begin{equation}
\begin{aligned}
&\min_{\bmi{x}\in\mathcal X}\ C(\bmi{x})\qquad
\mathrm{s.t.}\quad
\forall\,\bmi{\epsilon}\in\mathcal U,\ 
  \exists\,\bmi{y}\ \text{such that}\\
& \bmi{H}
  \bigl(\bmi{M}\bmi{y}-\hat{\bmi{d}}
  -\bmi{T}\bmi{\epsilon}\bigr)=\mathbf{0},\\
& -\bar{\bmi{f}}\le
  \bmi{\itGamma}
  \bigl(\bmi{M}\bmi{y}-\hat{\bmi{d}}
  -\bmi{T}\bmi{\epsilon}\bigr)
  \le\bar{\bmi{f}},\\
& \bmi{L}(\bmi{x})\le\bmi{y}
  \le\bmi{U}(\bmi{x}).
\end{aligned}
\label{model}
\end{equation}

\(\mathcal X\) is the feasible region respecting the base-case unit-wise and system-level constraints. \(\mathcal U\) is the uncertainty set considering renewable power output and load forecasting errors. \(\bmi{y}\) stacks post-redispatch outputs over hours and \(N-1\) topologies, with bounds \(\bmi{L}(\bmi{x})\) and \(\bmi{U}(\bmi{x})\) determined by unit capacities and adjustment limits. \(\bmi{M}\bmi{y}-\hat{\bmi{d}}-\bmi{T}\bmi{\epsilon}\) represents net bus injections. The balance matrix \(\bmi{H}\) sums net injections across buses. Line ratings and power transfer distribution factors (PTDFs) are given by \(\bar{\bmi{f}}\) and \(\bmi{\itGamma}\), respectively. The master problem (MP) minimizes \(C(\bmi{x})\) over \(\mathcal X\) using feedback from the \mbox{second-stage~SP}.

\looseness=-1 To test a candidate schedule \(\bmi{x}\) from MP, stack both sides of the balance and flow constraints in \eqref{model} as \(\bmi{D}\bmi{y}+\bmi{E}\bmi{\epsilon}\le\bmi{h}\). Assigning a nonnegative violation \(s_i\) in MW to each row gives the \mbox{second-stage~SP}:
\begin{equation}
\begin{aligned}
&\mathcal{SP}\mathord{:}\quad F(\bmi{x})=\max_{\bmi{\epsilon}\in\mathcal U}
  \min_{(\bmi{y},\bmi{s})\in
        \mathcal R(\bmi{x},\bmi{\epsilon})}
  \mathbf{1}^\top\bmi{s},\\[1pt]
&\mathcal R(\bmi{x},\bmi{\epsilon}):=\bigl\{(\bmi{y},\bmi{s}):
          \ \bmi{s}\ge\mathbf{0},\\
&\qquad \bmi{D}\bmi{y}-\bmi{s}
          \le\bmi{h}-\bmi{E}\bmi{\epsilon},\quad \bmi{L}(\bmi{x})\le\bmi{y}
          \le\bmi{U}(\bmi{x})\bigr\}.
\end{aligned}
\label{primal}
\end{equation}

The schedule is robustly feasible if and only if \(F(\bmi{x})=0\).

\subsection{Dual Extreme Points in the Max-Min Subproblem}
\begingroup
\setlength{\parskip}{.6pt}
\setlength{\jot}{.4pt}

For a given schedule \(\bmi{x}\) and scenario \(\bmi{\epsilon}\), the dual problem of the inner problem in \eqref{primal} is shown as \eqref{dual}. All candidate schedules and uncertainty scenarios share the same dual feasible region \(\mathcal D\).
\begin{equation}
\begin{aligned}
&\max_{(\bmi{\lambda},\bmi{\alpha},\bmi{\beta})\in\mathcal D}
\quad \bmi{\lambda}^\top(\bmi{E}\bmi{\epsilon}-\bmi{h})
-\bmi{\alpha}^\top\bmi{U}(\bmi{x})
+\bmi{\beta}^\top\bmi{L}(\bmi{x}),\\[1pt]
&\mathcal D:=\bigl\{(\bmi{\lambda},\bmi{\alpha},\bmi{\beta}):
\ \mathbf{0}\le\bmi{\lambda}\le\mathbf{1},\quad
\bmi{\alpha},\bmi{\beta}\ge\mathbf{0},\\
&\hspace{64pt}
\bmi{D}^\top\bmi{\lambda}+\bmi{\alpha}-\bmi{\beta}
=\mathbf{0}\bigr\}.
\end{aligned}
\label{dual}
\end{equation}

\(\bmi{\lambda}\) are the Lagrange multipliers for the balance and flow constraints, and \(\bmi{\alpha}\) and \(\bmi{\beta}\) are those for the upper and lower output bounds, respectively. The unit cost of each slack \(s_i\) gives \(\lambda_i\le 1\). The base dispatch and sufficiently large slacks give a feasible inner solution, and the total violation is bounded below by zero. By strong duality, the minimum violation equals the maximum in \eqref{dual}. Since \(\mathcal D\) is a pointed polyhedron, this maximum is attained at a dual extreme point \((\tilde{\bmi{\lambda}},\tilde{\bmi{\alpha}},\tilde{\bmi{\beta}})\), denoted as DEP.

To characterize these DEPs, let \(J=\{i:0<\lambda_i<1\}\). Among the system multipliers, only those indexed by \(J\) can vary in both directions within their bounds. Letting \(\bmi{r}=\bmi{D}^\top\bmi{\lambda}\), we have \(\beta_j-\alpha_j=r_j\). At a DEP, at least one multiplier in each bound pair is zero, so both vanish on \(K=\{j:r_j=0\}\). The rank condition below tests whether the stationary equation on \(K\) uniquely determines the fractional multipliers indexed by \(J\), with the \hyperlink{appendix.A.0}{detailed proof of Theorem 1} offered in~\paperref{appendix}.

\begingroup
\setlength{\abovedisplayskip}{5pt}
\setlength{\belowdisplayskip}{5pt}
\setlength{\abovedisplayshortskip}{4pt}
\setlength{\belowdisplayshortskip}{4pt}
\vspace{2pt}
\begin{theorem}\label{rank}
A point in \(\mathcal D\) is extreme if and only if
\begin{equation}
\begin{gathered}
\alpha_j=\max\{0,-r_j\},\qquad
\beta_j=\max\{0,r_j\}\qquad(\forall j),\\
\operatorname{rank}(\bmi{D}_{J,K})=|J|.
\end{gathered}
\label{rankeq}
\end{equation}
\end{theorem}
\endgroup
\par\addvspace{3.5pt}
\setlength{\abovedisplayskip}{5pt}
\setlength{\belowdisplayskip}{5pt}
\spaceskip=2.98pt plus 1.65pt minus .75pt\relax \noindent\smash{\textbf{\textit{Remark:}}} Since all scenarios share the same DEPs, we can maximize over scenarios independently for each DEP and then maximize over DEPs. For each DEP \(\bmi{v}=(\bmi{\lambda},\bmi{\alpha},\bmi{\beta})\in\operatorname{ext}(\mathcal D)\), let \(V_{\bmi{v}}(\bmi{x})\) denote the maximum of the dual objective in \eqref{dual} over all scenarios \(\bmi{\epsilon}\in\mathcal U\). \mbox{The worst-case violation is}
\begin{align}
F(\bmi{x})
&=\max_{\bmi{v}\in\operatorname{ext}(\mathcal D)}
  V_{\bmi{v}}(\bmi{x})\label{value}\\
&=\max_{\bmi{v}\in\operatorname{ext}(\mathcal D)}
  \max_{\bmi{\epsilon}\in\mathcal U}
  \bigl[\bmi{\lambda}^\top(\bmi{E}\bmi{\epsilon}-\bmi{h})-\bmi{\alpha}^\top\bmi{U}(\bmi{x})+\bmi{\beta}^\top\bmi{L}(\bmi{x})\bigr].
\notag
\end{align}

\par\endgroup
\subsection{Exact Solution of Single-Line Max-Min Subproblems}
\begingroup
\setlength{\abovedisplayskip}{4.5pt plus .5pt minus .5pt}
\setlength{\belowdisplayskip}{4.5pt plus .5pt minus .5pt}
\setlength{\abovedisplayshortskip}{4pt plus .5pt minus .5pt}
\setlength{\belowdisplayshortskip}{4pt plus .5pt minus .5pt}
To leverage the DEP structure in \mbox{\eqref{rankeq}--\eqref{value}}, we consider a relaxed max-min SP that retains the flow limits of a single line~\(\ell\):
\begin{equation}
\begin{aligned}
&F_\ell(\bmi{x})=
 \max_{\bmi{\epsilon}\in\mathcal U}
 \min_{(\bmi{y},\bmi{s}_\ell)\in\mathcal R_\ell(\bmi{x},\bmi{\epsilon})}
 \mathbf{1}^\top\bmi{s}_\ell,\\[1pt]
&\mathcal R_\ell(\bmi{x},\bmi{\epsilon}):=
 \bigl\{(\bmi{y},\bmi{s}_\ell):\ \bmi{s}_\ell\ge\mathbf{0},\\
&\quad -\bmi{s}_0^-\le
 \bmi{H}(\bmi{M}\bmi{y}-\hat{\bmi{d}}-\bmi{T}\bmi{\epsilon})
 \le\bmi{s}_0^+,\\
&\quad -\bar{\bmi{f}}_\ell-\bmi{s}_\ell^-\le
 \bmi{\itGamma}_\ell(\bmi{M}\bmi{y}-\hat{\bmi{d}}-\bmi{T}\bmi{\epsilon})
 \le\bar{\bmi{f}}_\ell+\bmi{s}_\ell^+,\\
&\quad \bmi{L}(\bmi{x})\le\bmi{y}\le\bmi{U}(\bmi{x})\bigr\}.
\end{aligned}
\label{restricted}
\end{equation}
\(\bmi{s}_\ell=\operatorname{col}(\bmi{s}_0^+,\bmi{s}_0^-,\bmi{s}_\ell^+,\bmi{s}_\ell^-)\). \(\bmi{\itGamma}_\ell\) and \(\bar{\bmi{f}}_\ell\) collect the PTDF rows and ratings for line \(\ell\). With the multipliers of the omitted constraints set to \(0\), the dual feasible region in \eqref{restricted} forms a face of \(\mathcal D\). Theorem~\ref{rank} and \eqref{value} therefore apply.

\lineskiplimit=.8pt\lineskip=.8pt\relax
To find the worst-case violation in \eqref{restricted}, we first maximize the dual objective over \(\mathcal U\) for a given dual direction. Let \(\bmi{\eta}\) and \(\bmi{\delta}\) denote the differences between the upper and lower multipliers for power balance and line \(\ell\), respectively. This gives the coefficient vector \(\bmi{w}=\bmi{H}^\top\bmi{\eta}+\bmi{\itGamma}_\ell^\top\bmi{\delta}\) for net bus injections and \(\bmi{r}=\bmi{M}^\top\bmi{w}\) for generator outputs. For flow-limit pair \(q\), the two nonnegative multipliers contribute \(-\bar f_{\ell q}(\lambda_q^++\lambda_q^-)\) to the dual objective. Given their difference \(\delta_q\), their minimum sum is \(|\delta_q|\), so the maximum contribution is \(-\bar f_{\ell q}|\delta_q|\). By \eqref{rankeq}, the bounds on generator output \(j\) contribute \(\min\{r_jL_j(\bmi{x}),r_jU_j(\bmi{x})\}\). Substitution into \eqref{value} obtains the maximum dual objective value over all scenarios in \(\mathcal U\) for the given dual direction \((\bmi{\delta},\bmi{\eta})\):
\begin{equation}
\begin{aligned}
V_\ell(\bmi{\delta},\bmi{\eta};\bmi{x})
={}&-|\bmi{\delta}|^\top\bar{\bmi{f}}_\ell
 +\max_{\bmi{\epsilon}\in\mathcal U}
 \bigl[-\bmi{w}^\top(\hat{\bmi{d}}+\bmi{T}\bmi{\epsilon})\bigr]\\
&+\sum_j\min\{r_jL_j(\bmi{x}),\,r_jU_j(\bmi{x})\}.
\end{aligned}
\label{scan}
\end{equation}
\par\addvspace{4pt}

\begingroup
\begin{theorem}\label{line}
\predisplaypenalty=100
\setlength{\baselineskip}{10.85pt}
\spaceskip=2.5pt plus 1.7pt minus .8pt\relax The Lagrange multipliers of line flow limits are binary at every DEP for \eqref{restricted}. The exact optimum value of \eqref{restricted} and a corresponding worst-case scenario can be obtained by scanning the finite set of candidate dual directions \(\mathcal C_\ell\), where \(\mathcal G_i\) indexes the generator outputs in balance row \(i\), \(r_j=\eta_i+c_j(\bmi{\delta})\) for \(j\in\mathcal G_i\), and~\(\bmi{c}(\bmi{\delta})=\bmi{M}^\top\bmi{\itGamma}_\ell^\top\bmi{\delta}\):
\begin{equation}
\begin{aligned}
&F_\ell(\bmi{x})=\max_{(\bmi{\delta},\bmi{\eta})\in\mathcal C_\ell}
 V_\ell(\bmi{\delta},\bmi{\eta};\bmi{x}),\\
&\mathcal C_\ell=\bigl\{(\bmi{\delta},\bmi{\eta})\mid
 \delta_q\in\{-1,0,1\},\ \forall q,\\
&\qquad\eta_i\in\{-1,1\}\cup\{-c_j(\bmi{\delta}):j\in\mathcal G_i\},
 \ \forall i\bigr\}.
\end{aligned}
\label{exact}
\end{equation}
\end{theorem}
\par\addvspace{4pt}
\setlength{\baselineskip}{10.85pt}
\lineskiplimit=.9pt\lineskip=.9pt\relax
\begin{IEEEproof}
We first show that the line multipliers are binary at every DEP. Consider flow-limit pair \(q\) and its associated balance row \(i\). Let \(\tau=\lambda_q^+-\lambda_q^-\). For \(j\in\mathcal G_i\), we have \(r_j=\eta_i+\tau\gamma_j\), where \(\gamma_j\) is the PTDF of line \(\ell\) at the bus of output \(j\) and satisfies \(|\gamma_j|\le1\). The balance and flow rows have zero coefficients outside \(\mathcal G_i\). Since the two rows in each pair are opposites, the rank condition in \eqref{rankeq} permits at most one fractional multiplier per pair.

Suppose, for contradiction, that a line multiplier is fractional. Then \(0<|\tau|<1\). By \eqref{rankeq}, the corresponding row must be nonzero on \(K\), so \(\gamma_j\neq0\) for some \(j\in K\cap\mathcal G_i\). Since \(r_j=0\), we have \(0<|\eta_i|=|\tau\gamma_j|<1\), implying that an associated balance multiplier is also fractional. However, \(r_j=0\) for all \(j\in K\cap\mathcal G_i\) gives \(\gamma_j=-\eta_i/\tau\), making the two corresponding rows proportional on \(K\). This contradicts the rank condition in \eqref{rankeq}. Hence both line multipliers are binary and \(\delta_q\in\{-1,0,1\}\).

We next show that the candidate values of \(\bmi{\eta}\) in \eqref{exact} suffice for a given \(\bmi{\delta}\). The generator term for output \(j\in\mathcal G_i\) in \eqref{scan} can change slope only at \(\eta_i=-c_j(\bmi{\delta})\), where \(r_j=0\). These interior breakpoints partition each interval \([-1,1]\) into subintervals. On each product of these subintervals, the generator terms are affine in \(\bmi{\eta}\), while the demand term is convex as a maximum of affine functions. Therefore, the objective in \eqref{scan} is convex on each such region and attains its maximum at a vertex. The vertex coordinates are precisely of the form listed in \eqref{exact}, so scanning \(\mathcal C_\ell\) gives \(F_\ell(\bmi{x})\). For a maximizing direction, any scenario attaining the maximum in \eqref{scan} yields this same dual value and is therefore a worst-case scenario of \eqref{restricted}. \textit{End of proof.}\IEEEQEDoff
\end{IEEEproof}
\endgroup

\par\endgroup
\subsection{Overall Solution Framework}
\label{sec:updates}
\lineskiplimit=.9pt\lineskip=.9pt\relax
\setlength{\baselineskip}{10.85pt}
Theorem~\ref{line} enables MP updates via fast DEP, as summarized in Algorithm~\ref{alg:framework}: At a master solution \(\bar{\bmi{x}}\), use DEP scanning in \eqref{exact} to obtain the optimal value \(F_\ell(\bar{\bmi{x}})\) of the single-line \mbox{max--min} SP for each line~\(\ell\). Let~\(F_{\tilde{\ell}}^{*}(\bar{\bmi{x}})=\max_{\ell}F_\ell(\bar{\bmi{x}})\), with an associated scenario \(\bmi{\epsilon}_{\tilde{\ell}}^{*}\) and dual direction \((\bmi{\delta}^{*},\bmi{\eta}^{*})\). If \(F_{\tilde{\ell}}^{*}(\bar{\bmi{x}})>0\), they can be used to update MP in either the CCG or BD framework, since the worst-case \mbox{violation}~\(F(\bar{\bmi{x}})\)~satisfies
\begin{equation}
F(\bar{\bmi{x}})\ \ge\ F_{\tilde{\ell}}^{*}(\bar{\bmi{x}})>0.
\label{witness}
\end{equation}

In the CCG framework, a redispatch vector and constraints for \(\bmi{\epsilon}_{\tilde{\ell}}^{*}\) are added to the MP. In the BD framework, cut \eqref{mastercut} is constructed from the same scenario and dual direction. The balance and retained flow multipliers are recovered as \(\lambda_{0i}^{\pm}=\max\{\pm\eta_i^{*},0\}\) and \(\lambda_q^{\pm}=\max\{\pm\delta_q^{*},0\}\), with the omitted flow multipliers set to zero. Equation~\eqref{rankeq} then gives \(\bmi{\alpha},\bmi{\beta}\), with \((\bmi{\lambda},\bmi{\alpha},\bmi{\beta})\in\mathcal D\). Since the lower and upper output bounds are maxima and minima of affine capacity and adjustment limits, respectively, select one term attaining each bound at \(\bar{\bmi{x}}\) to define \(\hat{\bmi{L}}(\bmi{x})\) and \(\hat{\bmi{U}}(\bmi{x})\). The validity of \eqref{mastercut} for every robustly feasible schedule follows from duality theory and the inequalities \(\hat{\bmi{L}}\le\bmi{L}\) and \(\hat{\bmi{U}}\ge\bmi{U}\). Moreover, cut \eqref{mastercut} excludes the current robustly infeasible schedule \(\bar{\bmi{x}}\), since its left-hand side equals \(F_{\tilde{\ell}}^{*}(\bar{\bmi{x}})>0\).
\begin{equation}
\bmi{\lambda}^\top(\bmi{E}\bmi{\epsilon}_{\tilde{\ell}}^{*}-\bmi{h})
-\bmi{\alpha}^\top\hat{\bmi{U}}(\bmi{x})
+\bmi{\beta}^\top\hat{\bmi{L}}(\bmi{x})\le0.
\label{mastercut}
\end{equation}

\par\addvspace{4pt}
\noindent\begin{minipage}{\columnwidth}
\footnotesize\raggedright
\refstepcounter{algorithm}\label{alg:framework}
\hrule height 0.6pt
\vspace{2pt}
\noindent\textbf{Algorithm~\thealgorithm}\enspace Dual Extreme-Point Scanning for Two-Stage RSCUC\par
\vspace{2pt}
\hrule height 0.4pt
\vspace{2pt}
\renewcommand{\arraystretch}{1.0}
\begin{tabular}{@{}r@{\hspace{0.5em}}p{\dimexpr\columnwidth-1.8em\relax}@{}}
1: & Initialize MP and feasibility tolerance \(\varepsilon_{\mathrm f}>0\).\\
2: & \textbf{repeat} solve MP for \(\bar{\bmi{x}}\); stop if infeasible.\\
3: & \hangindent=1em\hangafter=1\hspace*{1em}Solve \eqref{restricted} via DEP scanning \eqref{exact}; obtain a maximizing line \(\tilde{\ell}\) with \(F_{\tilde{\ell}}^{*}(\bar{\bmi{x}})\).\\
4: & \hangindent=1em\hangafter=1\hspace*{1em}\textbf{if} \(F_{\tilde{\ell}}^{*}(\bar{\bmi{x}})\ge\varepsilon_{\mathrm f}\), update MP with one CCG scenario or one BD cut~\eqref{mastercut}.\\
5: & \hangindent=1em\hangafter=1\hspace*{1em}\textbf{else} solve \eqref{primal} to update MP or certify robust feasibility.\\
6: & \textbf{until} robust feasibility is certified; return \(\bar{\bmi{x}}\).
\end{tabular}\par
\vspace{2pt}
\hrule height 0.4pt
\end{minipage}
\par\addvspace{2.5pt}

\lineskiplimit=0pt\lineskip=0pt\relax
\clearpage
\setlength{\baselineskip}{10.83pt}
\section{Case Studies}
\label{sec:cases}
\spaceskip=2.03pt plus 1.52pt minus .82pt\relax
\looseness=-1 The proposed method is tested for solution acceleration on modified RTS-24 and IEEE 118-bus systems with \(\pm\)10\% net-load uncertainty at a total of 8 and 18 buses, respectively, and for infeasibility detection on the IEEE 300-bus system with \(\pm\)20\% net-load uncertainty at a total of 38 buses. Ten cases with distinct net-load forecast profiles are tested on each system. Four baselines combine either CCG or BD framework with EP/BE~\paperref{ye}\paperref{zhang} to solve the max--min SP, denoted by \mbox{CCG-EP}, \mbox{CCG-BE}, \mbox{BD-EP}, and \mbox{BD-BE}. Their -p counterparts apply the proposed DEP scanning for master updates and use the same EP/BE method only if no~violation is found. All tests are conducted using Python~3.13.3 and COPT~8.0.5 on a PC equipped with a 13th Gen Intel Core i9-13905H processor, with the relative optimality gap set to 0.1\% for all MIPs.

\looseness=-1 Fig.~\ref{fig:box} shows the distributions of total solution times for two-stage RSCUC and the corresponding speedups. The proposed DEP method reduces both mean and median total solution times for CCG and BD with either EP or BE as the SP solver. The speedups based on mean total solution times range from 1.55\(\times\) to 3.73\(\times\) on RTS-24 and from 1.47\(\times\) to 2.02\(\times\) on the 118-bus system, with CCG-BE achieving the largest gain on~both~systems.

The SP speedups across different cases are shown in Fig.~\ref{fig:sp}, where SP time denotes the cumulative time spent on single-line scans and full max--min SP solves over all MP iterations. The proposed method reduces SP time in every tested case, with median speedups of \mbox{1.64\(\times\)--5.29\(\times\)} on RTS-24 and \mbox{1.45\(\times\)--3.15\(\times\)} on the 118-bus system. This acceleration results from direct MP updates whenever the DEP method identifies the worst violation case for single-line SPs, avoiding a full SP solve. Across the four baselines, SPs account for 81.91\% of runtime on RTS-24 and 78.17\% on the 118-bus system. This dominant share explains why reducing SP time substantially shortens the overall solution time, as shown in Fig.~\ref{fig:box}.

\begin{casefigure}{fig:box}
\includegraphics[width=\linewidth,trim=0bp 3.45bp 0bp 1.50bp]{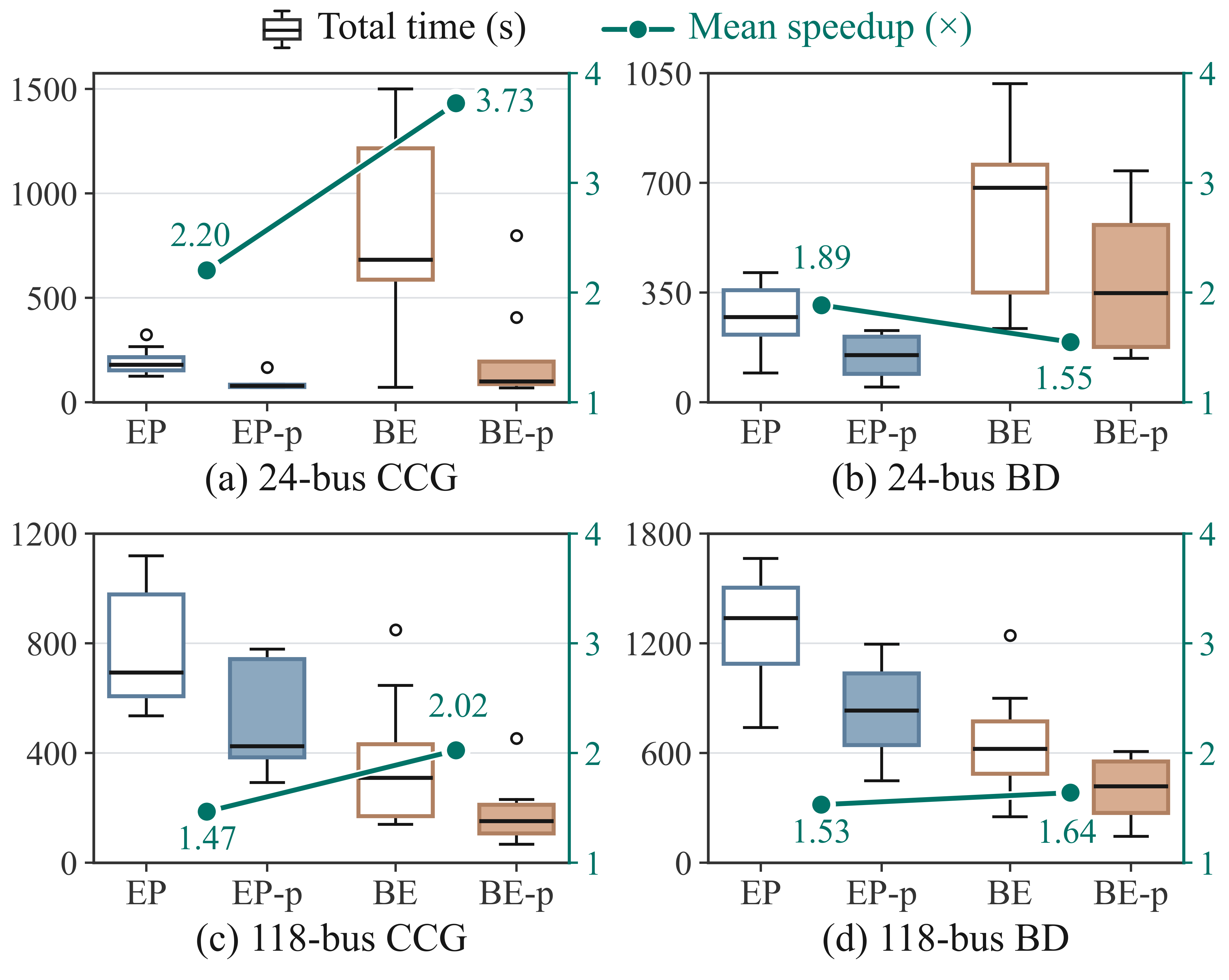}
\casecaption{Total solution times and mean speedups performance.}
\end{casefigure}

\begin{casefigure}{fig:sp}
\includegraphics[width=\linewidth,trim=0bp 3.45bp 0bp 1.50bp]{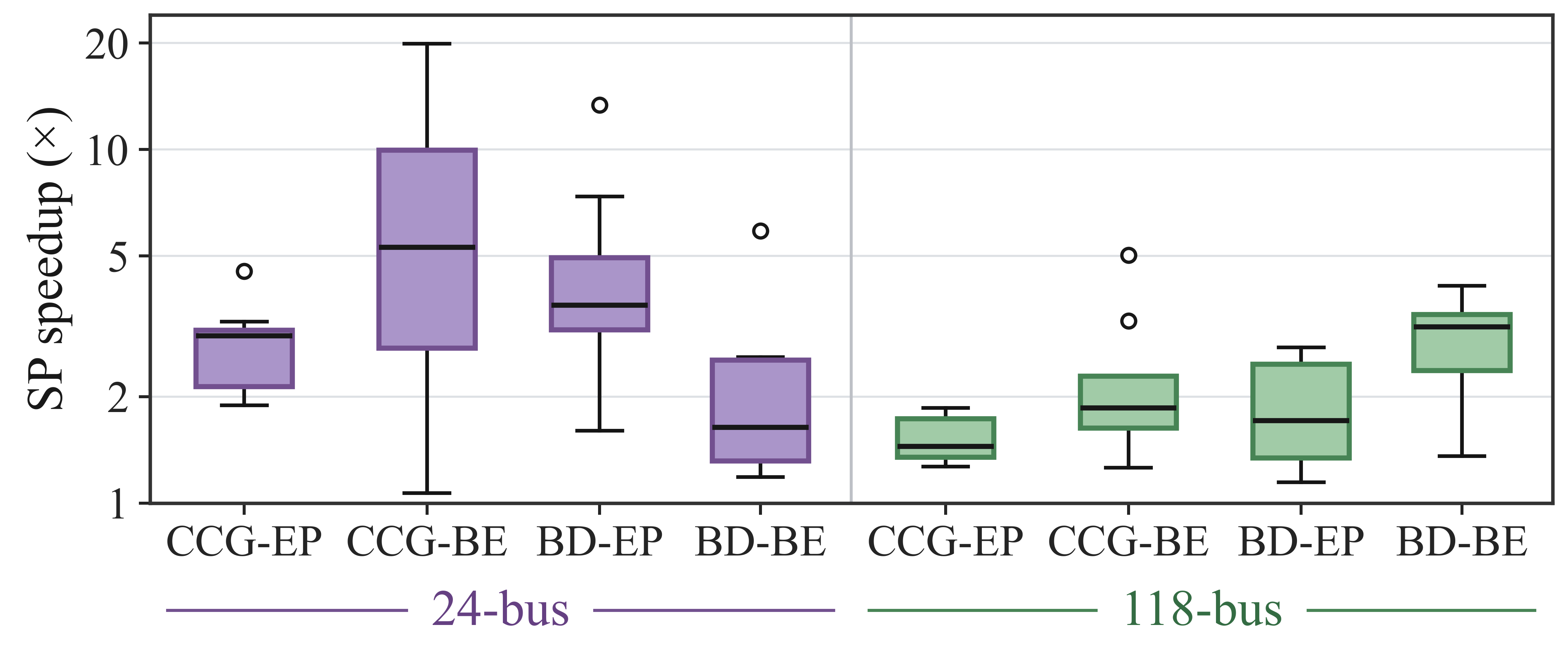}
\casecaption{Subproblem speedups across net-load cases on 24, 118-bus systems.}
\end{casefigure}

\begin{casetable}{tab:cost}{COST COMPARISON FOR TWO STAGE RSCUC}
\begin{tabular*}{\linewidth}{@{\extracolsep{\fill}}lrrrrrr@{}}
\toprule
 & \multicolumn{3}{c}{RTS-24} & \multicolumn{3}{c}{IEEE 118-bus}\\
\cmidrule(r{2pt}){2-4}\cmidrule(l{2pt}){5-7}
Method & \multicolumn{1}{c}{Baseline} & \multicolumn{1}{c}{Proposed} & \multicolumn{1}{c}{Gap (\%)} & \multicolumn{1}{c}{Baseline} & \multicolumn{1}{c}{Proposed} & \multicolumn{1}{c@{}}{Gap (\%)}\\
\midrule
CCG-EP & 962961.3 & 962843.9 & $-0.01219$ & 1391925.6 & 1391926.0 & $+0.00002$ \\
CCG-BE & 959704.1 & 959649.8 & $-0.00566$ & 1399854.5 & 1399852.9 & $-0.00011$ \\
BD-EP & 962688.8 & 962821.1 & $+0.01375$ & 1392243.9 & 1392223.1 & $-0.00150$ \\
BD-BE & 962733.6 & 962835.2 & $+0.01055$ & 1384907.3 & 1384926.8 & $+0.00141$ \\
\bottomrule
\end{tabular*}
\end{casetable}

\begin{casetable}{tab:infeas}{COMPARISON OF INFEASIBILITY DETECTION TIME}
\begin{tabular*}{\linewidth}{@{\extracolsep{\fill}}llrrr@{}}
\toprule
\multicolumn{2}{c}{Method} & \multicolumn{2}{c}{Mean time (s)} & Speedup\\
\cmidrule(r{3pt}){1-2}\cmidrule(lr{3pt}){3-4}
Baseline & Proposed & Baseline & Proposed & \\
\midrule
CCG-EP & CCG-EP-p & 497.61 & 20.33 & \textbf{24.48\(\times\)} \\
CCG-BE & CCG-BE-p & 166.90 & 18.52 & \textbf{9.01\(\times\)} \\
BD-EP & BD-EP-p & 353.36 & 15.55 & \textbf{22.72\(\times\)} \\
BD-BE & BD-BE-p & 119.67 & 15.97 & \textbf{7.49\(\times\)} \\
\bottomrule
\end{tabular*}
\end{casetable}

Table~\ref{tab:cost} shows that the fast DEP scanning yields nearly identical operating costs to the corresponding baselines, with relative deviations in mean costs below 0.014\% across both systems. Even for individual cases, the absolute relative deviations remain below 0.073\%. These results indicate that the proposed method accelerates the solution of two-stage RSCUC with negligible impact on cost optimality.

We further evaluate the DEP method for infeasibility detection in two-stage RSCUC. As shown in Table~\ref{tab:infeas}, under 20\% net-load uncertainty, the DEP scanning achieves speedups of 7.49-24.48\(\times\) on the IEEE 300-bus system, reducing mean detection times from \mbox{119.67-497.61s} to \mbox{15.55-20.33s}. The identified single-line worst-case scenarios typically suffice to establish MP infeasibility without waiting for the computationally demanding solution of the full SP.

\section{Conclusion}
This letter proposes a DEP scanning method to accelerate two-stage RSCUC. By exploiting the structural property of DEPs for the redispatch problem, solution to every single-line SP can be obtained via fast scan of finite candidate points, which enables master updates without solving time-consuming MIPs. Across different systems and cases, the DEP method achieves median SP speedups of \mbox{1.45\(\times\)--5.29\(\times\)} without sacrificing the optimality of two-stage RSCUC solutions. These results highlight the potential of exploiting the physical structure of power system scheduling problems to develop computationally efficient algorithms for large-scale robust optimization.

\spaceskip=1.85pt plus 1.35pt minus .66pt\relax

\clearpage
\input{appendix}
\end{document}

%% file: appendix.tex
\renewcommand{\theequation}{A\arabic{equation}}
\renewcommand{\theHequation}{A.\arabic{equation}}
\newcommand{\scletters}[1]{{\fontsize{8.04bp}{12bp}\selectfont #1}}
\newcommand{\appendixheading}{%
  \pdfbookmark[0]{APPENDIX A-PROOF OF THEOREM 1}{appendix.A}%
  \noindent\makebox[\linewidth][c]{\bfseries
  A\scletters{PPENDIX} A-P\scletters{ROOF OF} T\scletters{HEOREM} 1}\par
  \vspace{3.6bp}}

\setcounter{equation}{0}
\pagestyle{empty}
\setlength{\textwidth}{518.4bp}
\setlength{\textheight}{685.85bp}
\setlength{\oddsidemargin}{\dimexpr46.8bp-1in\relax}
\setlength{\evensidemargin}{\oddsidemargin}
\setlength{\topmargin}{\dimexpr56.15bp-1in\relax}
\setlength{\headheight}{0pt}
\setlength{\headsep}{0pt}
\setlength{\topskip}{11pt}
\spaceskip=0pt
\thinmuskip=3mu
\medmuskip=4mu plus 2mu minus 4mu
\thickmuskip=5mu plus 5mu
\tolerance=200
\pretolerance=100
\appendixfont
\makeatletter
\edef\encodingdefault{\f@encoding}
\edef\rmdefault{\f@family}
\makeatother
\setlength{\columnsep}{14.4bp}
\setlength{\dbltextfloatsep}{19bp}
\twocolumn[{%
  \centering\appendixfont
  {\fontsize{24bp}{27.6bp}\selectfont
   {\spaceskip=3.25pt\relax Dual Extreme Point Method for Accelerating Max-Min}\\
   Problems in Two-Stage Robust SCUC\par}
  \vspace{9.75bp}
  {\fontsize{11bp}{13bp}\selectfont
   Yan Meng, Lei Yan, \textit{Member, IEEE}, Jiayu Han,
   Hongxing Ye, \textit{Senior Member, IEEE},
   Zuyi Li, \textit{Fellow, IEEE}\par}
  \vspace{17.4bp}
}]
\raggedbottom
\appendixfont
\fontsize{10pt}{12bp}\selectfont
\setlength{\parindent}{10bp}
\setlength{\parskip}{0pt}
\setlength{\jot}{2pt}
\setlength{\abovedisplayskip}{4pt}
\setlength{\belowdisplayskip}{4pt}
\setlength{\abovedisplayshortskip}{3pt}
\setlength{\belowdisplayshortskip}{3pt}
\lineskiplimit=1pt
\lineskip=1pt
\hyphenpenalty=850
\relpenalty=10000
\binoppenalty=10000
\frenchspacing
\emergencystretch=1em
\appendixheading
Theorem~\ref{rank} characterizes the joint extreme points of the dual feasible region \(\mathcal D\) in \eqref{dual} of the letter. We first show how the system multipliers determine the generator-bound multipliers at an extreme point. We then derive the rank condition that rules out nonzero two-sided feasible perturbations.

Let \(\bmi v=(\bmi\lambda,\bmi\alpha,\bmi\beta)\in\mathcal D\), where \(\bmi\lambda\) contains the multipliers for power balance and line flow limits, and \(\bmi\alpha\) and \(\bmi\beta\) contain those for the upper and lower generator output bounds, respectively. By \eqref{dual}, the multipliers satisfy
\begin{equation}\label{app:dual}
\begin{gathered}
  \mathbf 0\le\bmi\lambda\le\mathbf 1,\qquad
  \bmi\alpha,\bmi\beta\ge\mathbf 0,\\
  \bmi D^\top\bmi\lambda+\bmi\alpha-\bmi\beta=\mathbf 0 .
\end{gathered}
\end{equation}
Let \(\bmi r=\bmi D^\top\bmi\lambda\). For each generator output \(j\), stationarity gives
\begin{equation}\label{app:diff}
  \beta_j-\alpha_j=r_j=\sum_i D_{ij}\lambda_i .
\end{equation}
Let \(J\) index the fractional system multipliers and \(K\) the generator outputs with zero coefficients in \(\bmi r\), i.e.,
\begin{equation}\label{app:sets}
 J=\{i:0<\lambda_i<1\},\qquad K=\{j:r_j=0\}.
\end{equation}
The submatrix \(\bmi D_{J,K}\) contains the rows of \(\bmi D\) indexed by \(J\) and the columns indexed by \(K\). The criterion in \eqref{rankeq} states that \(\bmi v\) is an extreme point of \(\mathcal D\) if and only if
\begin{equation}\label{app:criterion}
\begin{gathered}
 \alpha_j=\max\{0,-r_j\},\quad
 \beta_j=\max\{0,r_j\}\quad(\forall j),\\
 \operatorname{rank}(\bmi D_{J,K})=|J|.
\end{gathered}
\end{equation}

\textbf{\textit{Proof:}} A feasible point is extreme if and only if it cannot be expressed as the midpoint of two distinct feasible points. For a direction \(\Delta\bmi v=(\Delta\bmi\lambda,\Delta\bmi\alpha,\Delta\bmi\beta)\) and a step size \(t>0\), let
\begin{equation}\label{app:segment}
 \bmi v^+=\bmi v+t\Delta\bmi v,\qquad
 \bmi v^-=\bmi v-t\Delta\bmi v .
\end{equation}
Since \(\bmi v=(\bmi v^++\bmi v^-)/2\), extremality is equivalent to requiring that \(\bmi v^+,\bmi v^-\in\mathcal D\) imply \(\Delta\bmi v=\mathbf 0\).

\textit{Generator-bound multipliers.}
Suppose \(\alpha_j>0\) and \(\beta_j>0\) for some \(j\). For \(0<t<\min\{\alpha_j,\beta_j\}\), set
\begin{equation}\label{app:pair}
   \alpha_j^\pm=\alpha_j\pm t,\qquad
   \beta_j^\pm=\beta_j\pm t
\end{equation}
and leave all other multipliers unchanged. Both pairs remain nonnegative and satisfy \eqref{app:diff}, since \(\beta_j^\pm-\alpha_j^\pm=r_j\). The two resulting points are distinct and have midpoint \(\bmi v\). Therefore, at least one multiplier in each pair must be zero at an extreme point. Equation~\eqref{app:diff} then gives
\begin{equation}\label{app:pairs}
 (\alpha_j,\beta_j)=
 \begin{cases}
   (-r_j,0), & r_j<0,\\
   (0,0), & r_j=0,\\
   (0,r_j), & r_j>0 .
 \end{cases}
\end{equation}
This proves the first line of \eqref{app:criterion}. In particular, both bound multipliers vanish precisely for the outputs indexed by \(K\).

\newpage
\textit{Rank condition.}
Assume the first line of \eqref{app:criterion} holds and consider any direction for which both points in \eqref{app:segment} are feasible. Any change in a multiplier at a bound would violate that bound in one of the two directions. Thus, by \eqref{app:sets} and \eqref{app:pairs},
\begin{equation}\label{app:active}
 \begin{aligned}
   \Delta\lambda_i&=0 &&(i\notin J),\\
   \Delta\alpha_j=\Delta\beta_j&=0 &&(j\in K).
 \end{aligned}
\end{equation}
Taking the difference of the stationarity equations \eqref{app:diff} at \(\bmi v^+\) and \(\bmi v^-\) and dividing by \(2t\) yields
\begin{equation}\label{app:station}
 \Delta\beta_j-\Delta\alpha_j
 =\sum_{i\in J}D_{ij}\Delta\lambda_i \qquad(\forall j).
\end{equation}
For \(j\in K\), the left-hand side of \eqref{app:station} vanishes by \eqref{app:active}. Collecting these equations gives
\begin{equation}\label{app:kernel}
 \bmi D_{J,K}^{\top}\Delta\bmi\lambda_J=\mathbf 0 .
\end{equation}
For \(j\notin K\), the positive multiplier in \eqref{app:pairs} can vary to satisfy \eqref{app:station}. Thus, only the equations indexed by \(K\) restrict the possible changes in \(\bmi\lambda_J\).

\textit{Sufficiency.}
If \(\bmi D_{J,K}\) has full row rank, the columns of \(\bmi D_{J,K}^{\top}\) are linearly independent. Hence \eqref{app:kernel} implies \(\Delta\bmi\lambda_J=\mathbf 0\). Together with \eqref{app:active}, this gives \(\Delta\bmi\lambda=\mathbf 0\). Equation~\eqref{app:station} now gives \(\Delta\alpha_j=\Delta\beta_j\) for every \(j\). At least one multiplier in each pair is zero and must remain unchanged. Hence both perturbations vanish. Thus \(\Delta\bmi v=\mathbf 0\), and \(\bmi v\) is extreme.

\textit{Necessity.}
Suppose \(\operatorname{rank}(\bmi D_{J,K})<|J|\). Choose a nonzero solution \(\Delta\bmi\lambda_J\) of \eqref{app:kernel} and set \(\Delta\lambda_i=0\) for \(i\notin J\). Let \(\Delta\bmi r=\bmi D^\top\Delta\bmi\lambda\). By \eqref{app:kernel}, \(\Delta r_j=0\) on \(K\). For \(j\notin K\), \eqref{app:pairs} identifies the unique positive multiplier in each pair. Adjusting only this multiplier gives
\begin{equation}\label{app:lift}
  (\Delta\alpha_j,\Delta\beta_j)=
  \begin{cases}
    (-\Delta r_j,0), & r_j<0,\\
    (0,0),           & r_j=0,\\
    (0,\Delta r_j),  & r_j>0 .
  \end{cases}
\end{equation}
This choice ensures \(\Delta\beta_j-\Delta\alpha_j=\Delta r_j\) for every \(j\), so both points in \eqref{app:segment} satisfy the stationarity equations. It remains to choose a common step size \(t>0\) such that
\begin{equation}\label{app:step}
 \begin{aligned}
  t|\Delta\lambda_i| &<\min\{\lambda_i,1-\lambda_i\} &&(\Delta\lambda_i\ne 0),\\
  t|\Delta\alpha_j|  &<\alpha_j &&(\Delta\alpha_j\ne 0),\\
  t|\Delta\beta_j|   &<\beta_j  &&(\Delta\beta_j\ne 0).
 \end{aligned}
\end{equation}
Only fractional system multipliers and positive bound multipliers change. The right-hand sides in \eqref{app:step} are therefore strictly positive. Since there are finitely many inequalities, a sufficiently small \(t>0\) satisfies them all. Both points in \eqref{app:segment} are then feasible and distinct because \(\Delta\bmi\lambda_J\ne\mathbf 0\). Their midpoint \(\bmi v\) cannot be extreme. This proves the necessity of full row rank and establishes \eqref{app:criterion}.

End of proof.

%% file: main.bbl
\begin{thebibliography}{8}
\fontsize{8pt}{9pt}\selectfont
\setlength{\itemsep}{1pt}\setlength{\parsep}{0pt}
\bibitem{wei} W. Wei and J. Wang, \emph{Modeling and Optimization of Interdependent Energy Infrastructures}. Cham, Switzerland: Springer, 2020.
\bibitem{zeng} B. Zeng and L. Zhao, ``Solving two-stage robust optimization problems using a column-and-constraint generation method,'' \emph{Oper. Res. Lett.}, vol. 41, no. 5, pp. 457-461, 2013.
\bibitem{rahmaniani} R. Rahmaniani, T. G. Crainic, M. Gendreau, and W. Rei, ``The Benders decomposition algorithm: A literature review,'' \emph{Eur. J. Oper. Res.}, vol. 259, no. 3, pp. 801-817, 2017.
\bibitem{congestion} H. Ye and Z. Li, ``Necessary conditions of line congestions in uncertainty accommodation,'' \emph{IEEE Trans. Power Syst.}, vol. 31, no. 5, pp. 4165-4166, Sep. 2016.
\bibitem{ye} H. Ye, J. Wang, and Z. Li, ``MIP reformulation for max-min problems in two-stage robust SCUC,'' \emph{IEEE Trans. Power Syst.}, vol. 32, no. 2, pp. 1237-1247, 2017.
\bibitem{zhang} R. Zhang, K. Qu, C. Zhao, and W. Huang, ``Robust distribution network reconfiguration using mapping-based column-and-constraint generation,'' \emph{IEEE Trans. Power Syst.}, vol. 41, no. 5, pp. 3636-3649, Sep. 2026.
\bibitem{simchilevi} D. Simchi-Levi, H. Wang, and Y. Wei, ``Constraint generation for two-stage robust network flow problems,'' \emph{INFORMS J. Optim.}, vol. 1, no. 1, pp. 49--70, 2019.
\bibitem{appendix} Y. Meng, ``Appendix for Dual Extreme Points''.[Online]. \href{https://bit.ly/Appendix_DEP_maxmin}{https://bit.ly/\allowbreak Appendix\_\allowbreak DEP\_\allowbreak maxmin}
\end{thebibliography}
